\documentclass[reqno, 12pt]{amsart}

\usepackage{mathrsfs}
\usepackage{amscd}
\usepackage{amsmath}
\usepackage{latexsym}
\usepackage{amsfonts}
\usepackage{amssymb}
\usepackage{amsthm}
\usepackage{graphicx}
\usepackage{hyperref}
\usepackage{makecell}
\usepackage{array}
\usepackage{booktabs}
\usepackage{multirow}
\usepackage{color,xcolor}

\newtheorem{theorem}{Theorem}[section]
\newtheorem{proposition}[theorem]{Proposition}

\newtheorem{lemma}[theorem]{Lemma}
\newtheorem{definition}[theorem]{Definition}

\newtheorem{remark}[theorem]{Remark}

\numberwithin{equation}{section}

\title[Stability of shape identification in inverse medium scattering problems]{Stability of Shape identification in inverse medium scattering problems by a single far-field pattern}

\author[R. Sun]{Rong Sun}
\address{KLAS, School of Mathematics and Statistics, Northeast Normal University,
Changchun, Jilin 130024, China}
\email{sunr409@nenu.edu.cn}

\author[G. Yuan]{Ganghua Yuan}
\address{KLAS, School of Mathematics and Statistics, Northeast Normal University,
Changchun, Jilin 130024, China}
\email{yuangh925@nenu.edu.cn}


\begin{document}

\begin{abstract}
This paper is concerned with the stability of shape determination for penetrable convex polygons in two dimensions from a single
far-field pattern generated by an incident plane wave at a fixed frequency.
We derive a double-logarithmic stability estimate for the recovery of the shape of the scatterer.
In contrast to the stability result in \cite{BlastenLiu}, we have removed the restrictive non-vanishing total wave assumption.  
The key ingredient of the proof is the use of harmonic polynomial approximation and Laplace transforms to establish a uniform lower bound for the corner integral.
\end{abstract}

\maketitle

\section{Introduction}

In this paper, we consider the scattering of a time-harmonic plane wave by a penetrable obstacle $D\subset\mathbb{R}^2$ embedded in a homogeneous background medium. 
Let $q\in L^\infty(\mathbb{R}^2)$ denote the square of the refractive index.
We assume that $q = 1$ in the homogeneous background $D^e := \mathbb{R}^2 \setminus \overline{D}$.
Write $B_r(x)$ for the open disk of radius $r$ centered at $x$ and $B_r=B_r(0)$.
Fix $R>1$. 
We assume that $\operatorname{supp}(q-1) \subset B_R$. 
The inhomogeneous medium $D$ is referred
to as the \emph{scatterer}.


For a fixed wavenumber $k>0$ and incident direction $d_0\in\mathbb{S}^1$, let
\begin{equation*}
    u^i(x)=\mathrm{e}^{\mathrm{i}k d_0\cdot x}.
\end{equation*}
Let $u=u^i+u^s$ denote the total field generated by $u^i$, where $u^s$ is the outgoing scattered field which satisfies the Sommerfeld radiation condition
\begin{equation}\label{radiation}
    \lim_{r\to\infty} r^{1/2}
       \left(\partial_r u^s-\mathrm{i}k u^s\right)=0,
\end{equation}
uniformly in $\hat x=x/|x|\in\mathbb{S}^1$, where $r=|x|$. The total field satisfies
\begin{equation}\label{model}
    \Delta u+k^2q u=0\qquad\text{in }\mathbb{R}^2,
\end{equation}
where 
\begin{equation*}
 q = 1 + \chi_{D}\varphi, \qquad D \subset B_R,
\end{equation*}
 $D$ is an open convex polygon and $\varphi \in L^\infty(D)$ is extended by zero outside $D$. 
 
Across the interface $\partial D$, we assume the continuity of the total field and its normal derivative, i.e.,
\begin{equation}\label{trans}
 u^+ = u^-, \qquad \partial_\nu u^+ = \partial_\nu u^- \quad \text{on } \partial D.
\end{equation}
Here, the superscripts `$+$' and `$-$' denote approaching $\partial D$ from the exterior and interior, respectively. $\nu$ denotes the outward unit normal vector to $\partial D$.
The unique solvability of the scattering problem
\eqref{radiation}--\eqref{trans} in $H^2_{\mathrm{loc}}(\mathbb{R}^2)$
is well known if $q\in L^\infty(\mathbb{R}^2)$ and
$\operatorname{Im}q\geq 0$ almost everywhere
(see, e.g., \cite[Theorem 2.4 and Remark 2.2]{BHG26} or
\cite[Chapter 8]{CK98}).
By the Sommerfeld radiation condition, the scattered field $u^s$ admits the asymptotic expansion
\begin{equation}\label{farfield}
 u^s(x) = \frac{\mathrm{e}^{\mathrm{i}k|x|}}{\sqrt{|x|}}
 \left(u^\infty(\hat{x}) + \mathcal{O}\left(\frac{1}{|x|}\right)\right),
 \qquad |x| \to \infty,
\end{equation}
uniformly in the observation direction $\hat{x} := x/|x| \in \mathbb{S}^1$. The function $u^\infty$ is real-analytic on $\mathbb{S}^1$ and is referred to as the \emph{far-field pattern} or the \emph{scattering amplitude} corresponding to $u^i$.


The inverse medium scattering problem aims to determine the shape and material properties of an inhomogeneous medium from scattered waves.
It has important applications in radar imaging, medical imaging and nondestructive testing.
The unique determination of the shape of impenetrable polyhedral scatterers from far-field measurements has been well studied \cite{CK98,Isakov06}. 
Uniqueness from a single incident plane wave was established for sound-soft polyhedral scatterers \cite{AR05,CY03} and for sound-hard polyhedral obstacles \cite{EY06,EY08}.
Related results for more general sound-hard scatterers and polygonal scatterers of mixed type can be found in \cite{LZ06,LZ08}.
These results rely mainly on the reflection principle for the Helmholtz equation with homogeneous Dirichlet or Neumann boundary conditions.


For penetrable scatterers, however, the transmission conditions across the interface make the reflection principle inapplicable, and the unknown material properties give rise to an additional difficulty. 
Early uniqueness and reconstruction results for penetrable scatterers relied on far-field data from all incident directions \cite{Isakov90,Kirsch02,KK93}.
A more challenging problem is to uniquely determine the shape of a penetrable scatterer from a single far-field pattern.
Some related results can be found in \cite{HLL15,Ikehata99}, where specific assumptions are imposed. 
For instance, the solution is assumed to be non-vanishing at the corresponding support point in \cite{Ikehata99}.

A major development came from the study of corner scattering. The absence of non-scattering wavenumbers was established for scatterers with rectangular corners and later extended to strictly convex corners in two dimensions \cite{BPS14,PSV17}. These results showed the importance of corner geometry in inverse scattering and provided new tools for shape determination from a single incident wave.
Subsequently, unique recovery of penetrable convex polygons and polyhedra from a single far-field pattern was established under strong regularity assumptions on the refractive index \cite{EH15}. 
This result was later extended to two-dimensional convex polygons under weaker assumptions \cite{HSV16}. In particular, the contrast is required to be H\"older continuous and non-vanishing only near the vertices. The proof relies on complex geometrical optics (CGO) solutions and the properties of the Laplace transforms of homogeneous harmonic polynomials over sectors.

Once uniqueness has been established, a natural question is how measurement errors affect shape recovery.
A key tool is a quantitative version of Rellich's lemma, which relates the far-field error to the scattered field in the exterior domain.
For impenetrable scatterers, stability estimates were obtained for sound-soft obstacles in \cite{Isakov92,Isakov93,Rondi08} and for sound-hard polyhedral obstacles in \cite{LPRX17}. 
For penetrable scatterers, a double-logarithmic stability estimate for recovering the support of an inhomogeneous medium from a single far-field pattern was established in \cite{BlastenLiu}. The proof combines quantitative Rellich theorem with corner scattering estimates to bound the Hausdorff distance between two admissible polygons. 
However, this result requires a uniform positive lower bound on the modules of the total fields to estimate the corner integral. 
This leads to the question of whether the double-logarithmic stability estimate remains valid without assuming that the total fields are non-vanishing.

In this paper, we show that this is possible for penetrable convex polygons in two dimensions.
In particular, both the total field and its gradient are allowed to vanish simultaneously at a vertex of the scatterer.
The main difficulty lies in establishing a uniform lower bound for the corner integral in the presence of such vanishing. 
To overcome this difficulty, we employ a doubling inequality
for elliptic systems \cite{AMRV} to control the local growth
of the total field.
Combining CGO solutions with harmonic polynomial approximation, we establish a uniform lower bound for the Laplace transforms of these polynomials over sectors.
This enables us to remove the non-vanishing assumption on the total fields in the two-dimensional stability result of \cite{BlastenLiu} and retain a double-logarithmic stability estimate for shape determination from a single far-field pattern at a fixed frequency.

The rest of this paper is organized as follows.
In Section~\ref{sec:main}, we introduce some notation and state our main result.
In Section~\ref{sec:green}, we derive an integral identity and establish an upper bound for the corner integral.
In Section~\ref{sec:lower}, we establish a uniform lower
bound for the corner integral by combining a doubling
inequality, harmonic polynomial approximation and
Laplace transforms.
Finally, we prove the main theorem in Section ~\ref{sec:proof}.

\section{Notation and main result}\label{sec:main}

Fix $0 < \ell \leq 1$, $0 < \omega_- \leq \omega_+ < \pi$, $0 < \alpha \leq 1$ and $0 < \mu \leq \mathcal{M} < \infty$. For $j = 1,2$, we consider
\begin{equation*}
 q_j = 1 + \chi_{D_j}\varphi_j, \qquad D_j \subset B_R,
\end{equation*}
where $D_j$ is an open convex polygon and $\varphi_j \in L^\infty(D_j)$ is extended by zero outside $D_j$. 
For the incident wave $u^i(x)=\mathrm{e}^{\mathrm{i}k d_0\cdot x}$ with $d_0 \in \mathbb{S}^1$, let $u_j = u^i + u_j^s$ be the total field corresponding to $q_j$ and denote the far-field pattern of $u_j^s$ by $u_j^\infty$.

We impose the following a priori bounds on the geometry of $D_j$ and the coefficient $q_j$.

\begin{definition}[A priori bounds]\label{def:apriori}
For $j = 1,2$, the pair $(D_j,q_j)$ is said to be admissible if the following conditions hold.
\begin{enumerate}
    \item The distance from each vertex of $D_j$ to any non-adjacent edge is at least $\ell$.
    \item The interior angles of $D_j$ are at least $\omega_-$ and at most $\omega_+$.
    \item $\|\varphi_j\|_{L^\infty(D_j)}\leq\mathcal{M}$ and $\operatorname{Im}\varphi_j\geq 0$ almost everywhere in $D_j$.
    \item For each vertex $x_c$ of $D_j$,
    \begin{equation}\label{contrast}
        \|\varphi_j\|_{C^{0,\alpha}(\overline{D_j \cap B_\ell(x_c)})} \leq \mathcal{M},
        \qquad |\varphi_j(x_c)| \geq \mu,
    \end{equation}
    where $\varphi_j(x_c)$ is understood in the sense of the continuous extension from the interior of $D_j$.
\end{enumerate}
\end{definition}

For nonempty compact sets $A,B\subset\mathbb{R}^2$, define
\begin{equation*}
 d_H(A,B)=\max\left\{\sup_{x\in A}\operatorname{dist}(x,B),
    \sup_{x\in B}\operatorname{dist}(x,A)\right\}.
\end{equation*}
The a priori parameters consist of $k$, $d_0$, $R$, $\ell$, $\omega_-$, $\omega_+$, $\alpha$, $\mathcal{M}$, $\mu$ and the bound $S$ specified in the following theorem.

\begin{theorem}\label{shape stability}
Let $(D_j,q_j)$, $j=1,2$, be admissible pairs in the
sense of Definition~\ref{def:apriori}. Suppose that
\begin{equation*}
    \|u_j^s\|_{H^2(B_{2R})}\leq S,\qquad j=1,2,
\end{equation*}
where $S\geq 1$ is a fixed a priori bound. Let
\begin{equation*}
    H=d_H(\overline{D_1},\overline{D_2})
    \quad\text{and}\quad
    \varepsilon=\|u_1^\infty-u_2^\infty\|_{L^2(\mathbb{S}^1)}.
\end{equation*}
Let $K$ be the constant given by Lemma \ref{lem:mass}.  There exist positive constants $C$ and $\varepsilon_0$, depending only on the a priori parameters,
such that if $0<\varepsilon<\varepsilon_0$, then
\begin{equation}\label{shape-stability}
    H\leq C\left[\log\log\left(
    \frac{S}{\varepsilon}\right)\right]^{-\frac{1}{4(K+3)}}.
\end{equation}
\end{theorem}
Unless otherwise indicated, $c$ and $C$ denote positive constants that depend only on the a priori parameters and may change from line to line.

\begin{remark}
A similar stability result is proved in \cite{BlastenLiu} under a restrictive non-vanishing total wave assumption (see \cite[Defintion 2.4]{BlastenLiu}), which means that given any incident plane wave $u^i$
the total wave $u$ vanishes nowhere in $B_R \backslash \mathrm{supp}  V$.
We emphasize that no non-vanishing total wave assumption is imposed on the total fields in Theorem \ref{shape stability}. The key ingredient of the proof is the use of harmonic polynomial approximation and Laplace transforms
\end{remark}

\begin{remark}
The uniqueness result for the shape identification problem in this paper is first proved in \cite{HSV16}.
\end{remark}

\section{Propagation of smallness and an integral identity}\label{sec:green}

In this section, we first establish an integral identity on the convex hull of the two polygons by Green's second identity. Then we derive an upper bound for the corner integral in terms of the far-field discrepancy $\varepsilon$ and the Hausdorff distance $H$ by means of CGO solutions and the propagation of smallness estimate.

Assume $H>0$ and set
\begin{equation*}
    Q=\operatorname{conv}(\overline{D_1}\cup\overline{D_2}),
    \qquad w=u_1-u_2=u_1^s-u_2^s .
\end{equation*}
Since the distance to a closed convex set is convex, its maximum over a closed polygon is attained at a vertex.
Interchanging the indices if necessary, we can therefore choose a vertex $x_c$ of $D_1$ such that $\operatorname{dist}(x_c,\overline{D_2})=H$.

We recall the following geometric result from \cite[Lemma 8.1]{BlastenLiu}.

\begin{lemma}\label{lem:hull}
If $x_c$ is a vertex of $D_1$ such that
\[
\operatorname{dist}(x_c,\overline{D_2}) = H,
\]
then $x_c$ is a vertex of $Q$.
Moreover, if $\omega$ and $\omega_Q$ denote the interior angles of $D_1$ and $Q$ at $x_c$, respectively, then
\begin{equation*}
    \omega_Q\leq(\pi+\omega)/2\leq(\pi+\omega_+)/2<\pi .
\end{equation*}
\end{lemma}

This angle bound provides a single direction of exponential decay throughout $Q$. We construct the test solutions explicitly.

\begin{lemma}
\label{lem:decaying-helmholtz-exponential}
Let $d=(d_1,d_2)$ be the inward unit vector along the bisector of the angle of $Q$ at $x_c$, and set $d^\perp=(-d_2,d_1)$ orthogonal to $d$.
For $s > 0$, $\lambda \in [1, 2]$, and $\sigma \in \{-1, 1\}$, set
\begin{equation}\label{test}
  \rho_{s,\lambda,\sigma} = \frac{\lambda}{s}d + \sigma \mathrm{i}\sqrt{\frac{\lambda^2}{s^2} + k^2}\,d^\perp,
\qquad
  E_{s,\lambda,\sigma}(x) = \mathrm{e}^{-\rho_{s,\lambda,\sigma}\cdot(x - x_c)}.
\end{equation}
Then $\rho_{s,\lambda,\sigma} \cdot \rho_{s,\lambda,\sigma} + k^2 = 0$ and
\begin{equation}\label{eq:phase-decay}
\operatorname{Re}\left(\rho_{s,\lambda,\sigma} \cdot \left(x - x_c\right)\right)
\geq c_0 \frac{\lambda}{s}\left|x - x_c\right|,
\qquad x \in Q,
\end{equation}
where $c_0 = \cos\left((\pi + \omega_+)/4\right) > 0$. Consequently, $\left(\Delta + k^2\right)E_{s,\lambda,\sigma} = 0$ in $\mathbb{R}^2$.
\end{lemma}

\begin{proof}
By convexity, every $x\in Q\setminus\{x_c\}$ makes an angle of at most $\omega_Q/2$ with $d$ when viewed from $x_c$. Lemma~\ref{lem:hull} thus gives
\begin{equation}\label{cone}
    d\cdot(x-x_c)\geq\cos(\omega_Q/2)|x-x_c|\geq c_0|x-x_c|
    \qquad (x\in Q).
\end{equation}
Taking the real part in \eqref{test} gives \eqref{eq:phase-decay}. 
By calculation, we have $\rho_{s,\lambda,\sigma} \cdot \rho_{s,\lambda,\sigma}=\lambda^2/s^2-(\lambda^2/s^2+k^2)=-k^2$. 
It follows that $(\Delta + k^2)E_{s,\lambda,\sigma} = 0$ in $\mathbb{R}^2$, which completes the proof.
\end{proof}

To estimate the boundary term, we apply the two-dimensional version of \cite[Proposition~5.10]{BlastenLiu}.
By Definition \ref{def:apriori}, the a priori bound on the scattered fields in Theorem \ref{shape stability} and the estimate $\|u^i\|_{H^2(B_{2R})} \leq C(k,R)$, we obtain the following lemma.

\begin{lemma}\label{lem:far-field}
Let $(D_j,q_j)$, $j = 1,2$, be admissible pairs in the sense of Definition \ref{def:apriori}, and assume that the scattered fields satisfy the a priori bound in Theorem \ref{shape stability}. Then $w$ and $\nabla w$ are continuous in a neighborhood of $Q$. There exist constants $0 < \varepsilon_m < S/\mathrm{e}$ and $C > 0$, depending only on $k$, $R$, $\mathcal{M}$ and $S$, such that if $0 < \varepsilon \leq \varepsilon_m$, then
\begin{equation}\label{eq:far-field-to-convex-hull}
 \sup_{\partial Q}\left(|w| + |\nabla w|\right)
 \leq C\left[\log\log\left(\frac{S}{\varepsilon}\right)\right]^{-1/2}.
\end{equation}
\end{lemma}

Following the approach in \cite{BPS14,HSV16,PSV17},
we derive an integral identity on the convex hull $Q$
by Green's formula.
We then apply Lemma~\ref{lem:far-field} to estimate
the resulting boundary integral.

\begin{proposition}[Integral identity on the convex hull]\label{prop:upper}
Under the assumptions of Lemma \ref{lem:far-field}, 
for any $E = E_{s,\lambda,\sigma}$ defined in \eqref{test}, the following integral identity holds:
\begin{equation}\label{green}
 k^2\left(\int_{D_1}\varphi_1 u_1 E\,\mathrm{d}x
 - \int_{D_2}\varphi_2 u_2 E\,\mathrm{d}x\right)
 = \int_{\partial Q}\left(w\partial_\nu E - E\partial_\nu w\right)\,\mathrm{d}\sigma_x,
\end{equation}
where $\nu$ denotes the outward unit normal to $\partial Q$. Let $0 < \varepsilon \leq \varepsilon_m$ and set
\begin{equation*}
 \delta = \left[\log\log\left(\frac{S}{\varepsilon}\right)\right]^{-1/2}.
\end{equation*}
Moreover, for $0 < s < 1$, we have
\begin{equation}\label{upper}
 \max_{\substack{1 \leq \lambda \leq 2\\ \sigma = \pm 1}}
 \left|\int_{D_1}\varphi_1 u_1 E_{s,\lambda,\sigma}\,\mathrm{d}x\right|
 \leq C\left(s^{-1}\delta + \mathrm{e}^{-c_0H/s}\right),
\end{equation}
where $C > 0$ depends only on $k$, $R$, $\mathcal{M}$ and $S$.
\end{proposition}

\begin{proof}
For brevity, write $E=E_{s,\lambda,\sigma}$ and $\rho=\rho_{s,\lambda,\sigma}$. 
By \eqref{model}, $w = u_1 - u_2$ satisfies
\[
\left(\Delta + k^2\right)w
= -k^2\left(\chi_{D_1}\varphi_1 u_1 - \chi_{D_2}\varphi_2 u_2\right).
\]
Since $\left(\Delta + k^2\right)E = 0$, applying Green's second identity to $w$ and $E$ gives \eqref{green}.

By the choice of $x_c$, we have $\left|x - x_c\right| \geq H$ for every $x \in D_2$. 
Moreover, $\|u_2\|_{L^2(D_2)}\leq\sqrt{\pi}R+S$.
Using \eqref{eq:phase-decay} and $\lambda \geq 1$, we obtain
\begin{align*}
\left|\int_{D_2}\varphi_2 u_2 E\,\mathrm{d}x\right|
&\leq \mathrm{e}^{-c_0 H/s}\int_{D_2}\left|\varphi_2 u_2\right|\,\mathrm{d}x \\
&\leq \mathrm{e}^{-c_0 H/s}\left\|\varphi_2\right\|_{L^\infty\left(D_2\right)}
\left|D_2\right|^{1/2}\left\|u_2\right\|_{L^2\left(D_2\right)}\\
&\leq C\mathrm{e}^{-c_0 H/s}.
\end{align*}
It remains to bound the integral over $\partial Q$. Convexity and $Q\subset\overline{B_R}$ give $|\partial Q|\leq 2\pi R$. By \eqref{test} and \eqref{eq:phase-decay}, $|E|\leq1$ and $|\nabla E|=|\rho||E|\leq C s^{-1}|E|$ for $0<s<1$. Consequently, \eqref{eq:far-field-to-convex-hull} yields
\begin{equation*}
 \left|\int_{\partial Q}(w\partial_\nu E-E\partial_\nu w)\,\mathrm{d}\sigma_x\right|
 \leq C|\partial Q|\,(1+s^{-1})\delta\leq C s^{-1}\delta .
\end{equation*}
Substitution into \eqref{green} proves \eqref{upper}, uniformly in $\lambda$ and $\sigma$.
\end{proof}

\section{A uniform lower bound for the corner integral}\label{sec:lower}

We next establish a lower bound for the left-hand side of \eqref{upper}. Since the total field $u_1$ may vanish at $x_c$, we quantify its local modulus by its root mean square over disks centered at $x_c$.

\subsection{Doubling estimates and local growth of the total field}\label{sub:mass}

In what follows, write $u=u_1$ and $\Omega=B_{3R/2}$. For $x\in\overline B_R$, define
\begin{equation*}
  b_x(r)=\|u\|_{L^2(B_r(x))},
  \qquad
  A_x(r)=\frac{b_x(r)}{\sqrt{\pi}\,r}=\left(\frac{1}{|B_r|}\int_{B_r(x)}|u|^2\mathrm{d} z\right)^{1/2}.
\end{equation*}

The following lemma establishes uniform growth and lower bounds for $A_x(r)$. Its proof is based on the propagation of smallness estimate and the doubling inequality established in \cite[Theorems 3.2 and 3.4]{AMRV}, respectively. We first derive a uniform lower bound for the total field on disks of a fixed radius and then extend this estimate to smaller scales by iterating the doubling inequality.

\begin{lemma}[Uniform growth and lower bounds]
\label{lem:mass}
There exist constants $K \geq 1$, $0 < r_0 < \min\left\{1, R/4\right\}$ and $c, C > 0$, depending only on the a priori parameters, such that for every total field $u$ satisfying the assumptions of Theorem~\ref{shape stability} and every $x \in \overline{B_R}$,
\begin{equation}
\label{mass}
A_x(r) \geq c r^K, \qquad A_x(\beta r) \leq C \beta^K A_x(r),
\qquad 0 < r \leq \beta r \leq r_0, \quad \beta \geq 1.
\end{equation}
\end{lemma}

\begin{proof}
    Set $\Phi_k(z)=\tfrac{\mathrm{i}}{4}H_0^{(1)}(k|z|)$. By the Lippmann--Schwinger representation, we have
        \begin{equation*}
          u^i(x) = u(x) - k^2\int_{D_1}\Phi_k(x-z)\varphi_1(z)u(z)\,\mathrm{d}z.
        \end{equation*}
    Taking the $L^2(B_R)$ norm on both sides gives
        \begin{equation*}
            \left\|u^i\right\|_{L^2(B_R)}
            \leq \left\|u\right\|_{L^2(B_R)} + k^2\left\|\int_{D_1}\Phi_k(\cdot-z)\varphi_1(z)u(z)\,\mathrm{d}z\right\|_{L^2(B_R)}.
        \end{equation*}
    Since $|x-z| < 2R$ for $x \in B_R$ and $z \in D_1 \subset B_R$, we set $\widetilde{\Phi}_k = \chi_{B_{2R}}\Phi_k$ and $f = \chi_{D_1}\varphi_1 u$. 
    Note that $\Phi_k \in L^1(B_{2R})$ since it has only a logarithmic singularity at the origin. By Young's convolution inequality, we obtain
        \begin{align*}
            \left\|\int_{D_1}\Phi_k(\cdot-z)\varphi_1(z)u(z)\,\mathrm{d}z\right\|_{L^2(B_R)}
            =& \left\|\widetilde{\Phi}_k * f\right\|_{L^2(B_R)} 
            \leq \left\|\widetilde{\Phi}_k * f\right\|_{L^2(\mathbb{R}^2)} \\
            \leq& \left\|\widetilde{\Phi}_k\right\|_{L^1(\mathbb{R}^2)}\left\|f\right\|_{L^2(\mathbb{R}^2)} 
            = \left\|\Phi_k\right\|_{L^1(B_{2R})}\left\|\varphi_1 u\right\|_{L^2(D_1)} \\
            \leq& \mathcal{M}\left\|\Phi_k\right\|_{L^1(B_{2R})}\left\|u\right\|_{L^2(B_R)}.
        \end{align*}
    Since $|u^i(x)| = 1$, it follows that
        \begin{equation}\label{anchor}
            \sqrt{\pi}R = \left\|u^i\right\|_{L^2(B_R)}
            \leq \left(1 + k^2\mathcal{M}\left\|\Phi_k\right\|_{L^1(B_{2R})}\right)\left\|u\right\|_{L^2(B_R)}.
        \end{equation}
    Since $B_R \subset \Omega$, \eqref{anchor} yields
        \begin{equation*}
            \left\|u\right\|_{L^2(\Omega)}
            \geq \left\|u\right\|_{L^2(B_R)}
            \geq \frac{\sqrt{\pi}R}{1 + k^2\mathcal{M}\left\|\Phi_k\right\|_{L^1(B_{2R})}}
            =: c_* > 0.
        \end{equation*}
    On the other hand, by $u = u^i + u^s$ and the a priori bound on the scattered field, we have
        \begin{equation*}
            \left\|u\right\|_{H^{1/2}(\Omega)}
            \leq C_R\left\|u\right\|_{H^2(B_{2R})}
            \leq C_R\left(\left\|u^i\right\|_{H^2(B_{2R})} + S\right).
        \end{equation*}
    Combining these estimates gives
        \begin{equation}\label{normr}
            \left\|u\right\|_{L^2(\Omega)} \geq c_*,
            \qquad
            \frac{\left\|u\right\|_{H^{1/2}(\Omega)}}{\left\|u\right\|_{L^2(\Omega)}}
            \leq \frac{C_R\left(\left\|u^i\right\|_{H^2(B_{2R})} + S\right)}{c_*}
            \leq C,
        \end{equation}
    where $c_* = c_*(k, R, \mathcal{M})$ and $C = C(k, R, \mathcal{M}, S)$.

    Writing $U=(\Re u,\Im u)$, we have $|\Delta U_j|\le k^2(1+\mathcal{M})|U|$, $j=1,2$. 
    Thus we can apply \cite[Theorems~3.2 and~3.4]{AMRV} to this real two-component system in $\Omega$, including balls that intersect the medium interface. 
    Let $\vartheta$ be the smaller of the radius constants in \cite[Theorems~3.1 and~3.4]{AMRV}. Choose $0<r_0<\min\{1,\vartheta R/16\}$. Then
    \begin{equation*}
        \operatorname{dist}\left(x, \partial\Omega\right) = \frac{3R}{2} - |x| \geq \frac{R}{2} > \frac{4r_0}{\vartheta}
    \end{equation*}
    for every $x \in \overline{B_R}$.
    Thus, by the propagation of smallness estimate in \cite[Theorem 3.2]{AMRV} and \eqref{normr}, we obtain
        \begin{equation*}
            b_x(r_0) = \left\|u\right\|_{L^2(B_{r_0}(x))}
            \geq C_{r_0}\left\|u\right\|_{L^2(\Omega)}
            \geq C_{r_0}c_* =: c_1 > 0.
        \end{equation*}
    Moreover, taking $\bar{r} = R/4$ in \cite[Theorem 3.4]{AMRV}, we have $\operatorname{dist}\left(x, \partial\Omega\right) > \bar{r}$ and $r_0 < \vartheta\bar{r}/2$. Hence the doubling inequality gives
    \begin{equation*}
    \int_{B_{2r}(x)}|u|^2\,\mathrm{d}y
    \leq D^2\int_{B_r(x)}|u|^2\,\mathrm{d}y,
    \qquad 0 < r \leq r_0.
    \end{equation*}
    In view of the uniform bound for the norm ratio in \eqref{normr}, the constants $c_1$ and $D$ can be chosen uniformly for all admissible total fields and all $x \in \overline{B_R}$. Consequently,
    \begin{equation}\label{doubling}
    b_x(r_0) \geq c_1, \qquad b_x(2r) \leq D b_x(r),
    \qquad 0 < r \leq r_0.
    \end{equation}
    Enlarging $D$ if necessary, we may assume that $D \geq 2$. Set $K = \log_2 D \geq 1$.

    We next pass from doubling to an arbitrary factor $\beta$. For $1 < \beta \leq r_0/r$, let $m = \lceil\log_2 \beta\rceil$. Since $2^{m-1} < \beta\leq 2^m$ and $2^{m-1}r < \beta r \leq r_0$, iterating \eqref{doubling} yields
        \begin{equation*}
            b_x(\beta r) \leq b_x(2^m r) \leq D b_x(2^{m-1}r) \leq \cdots \leq D^m b_x(r).
        \end{equation*}
    Since $D^m \leq D^{1+\log_2 \beta} = D\beta^K$, we obtain
        \begin{equation*}
            A_x(\beta r) = \frac{b_x(\beta r)}{\sqrt{\pi}\beta r}
            \leq D\beta^{K-1}A_x(r) \leq D\beta^K A_x(r).
        \end{equation*}
    The case $\beta = 1$ is immediate.
    
    Taking $\beta = r_0/r$ and using the first inequality in \eqref{doubling}, we have
        \begin{equation*}
            c_1 \leq b_x(r_0) \leq D\left(\frac{r_0}{r}\right)^K b_x(r).
        \end{equation*}
    It follows that
        \begin{equation*}
            A_x(r) \geq \frac{c_1}{D\sqrt{\pi}r_0^K}r^{K-1} \geq cr^K,
        \end{equation*}
    where the last inequality follows from $0 < r \leq r_0 < 1$. This proves \eqref{mass}.
\end{proof}

\subsection{Approximation by harmonic polynomials}\label{sub:approx}

    Fix the vertex $x_c$ chosen in Section~\ref{sec:green}. By Lemma~\ref{lem:mass}, $A(s):=A_{x_c}(s)>0$ for $0<s\le r_0$. Set
        \begin{equation*}
             V_s(y)=\frac{u_1(x_c+sy)}{A(s)},\qquad \|f\|_t=\|f\|_{L^2(B_t)}.
        \end{equation*}
    By the change of variables $x = x_c + sy$ and the definition of $A(s)$, we have
        \begin{align*}
            \left\|V_s\right\|_t^2
            =& \frac{1}{A(s)^2}\int_{B_t}\left|u_1(x_c + sy)\right|^2\,\mathrm{d}y \\
            =& \frac{1}{s^2 A(s)^2}\int_{B_{st}(x_c)}\left|u_1(x)\right|^2\,\mathrm{d}x \\
            =& \frac{\pi t^2 A(st)^2}{ A(s)^2}.
        \end{align*}
    Taking square roots and using \eqref{mass} with $r=s$ and $\beta=t$, we obtain
        \begin{equation}\label{polygrow}
            \left\|V_s\right\|_1 = \sqrt{\pi}, \qquad
            \left\|V_s\right\|_t = \sqrt{\pi}\,t\frac{A(st)}{A(s)} \leq Ct^{K+1},
            \qquad 1 \leq t \leq r_0/s.
        \end{equation}
    Moreover, we have
        \begin{equation}\label{scale}
            \Delta_y V_s(y) = \frac{s^2}{A(s)}\left(\Delta_x u_1\right)(x_c + sy)
            = -s^2 k^2 q_1(x_c + sy)V_s(y).
        \end{equation}
    The last identity holds in the weak sense, since $u_1\in H^2_{\mathrm{loc}}(\mathbb{R}^2)$.

    Combining \eqref{polygrow} and \eqref{scale}, we deduce that, for each fixed $t \geq 1$ and $st \leq r_0$,
    \begin{equation*}
    \left\|\Delta_y V_s\right\|_t
    \leq s^2 k^2\left\|q_1\right\|_{L^\infty(\mathbb{R}^2)}\left\|V_s\right\|_t
    \leq C_t s^2.
    \end{equation*}
    Thus, $V_s$ has a fixed $L^2$ norm on $B_1$, while its Laplacian tends to zero in $L^2(B_t)$ as $s \to 0$. This motivates the approximation of $V_s$ by harmonic polynomials.
    Let $\mathcal{H}_N$ denote the space of complex-valued harmonic polynomials on $\mathbb{R}^2$ of degree at most $N$.

    The following lemma shows that $V_s$ can be uniformly approximated in $L^2(B_T)$ by harmonic polynomials of uniformly bounded degree for sufficiently small $s$.

    \begin{lemma}[Uniform approximation by harmonic polynomials]\label{lem:approx}
    Let $N=\lfloor K\rfloor$, where $K$ is given by Lemma~\ref{lem:mass}. For each $T\ge1$ and $0<\eta<\sqrt\pi/2$, there exists $s_0=s_0(T,\eta)>0$, depending only on $T,\eta$ and the a priori parameters, such that $s_0T\le r_0$ and for every $0<s<s_0$ there is a polynomial $P_s\in\mathcal{H}_N$ satisfying
        \begin{equation}\label{approx}
             \|V_s-P_s\|_T\le\eta,\qquad
             \sqrt\pi/2\le\|P_s\|_1\le 2\sqrt\pi.
        \end{equation}
    \end{lemma}

    \begin{proof}
        Take $1\le T<L$ with $sL\le r_0$. Let $h_s$ be harmonic in $B_L$ with boundary values $V_s$ on $\partial B_L$. The difference $w_s=V_s-h_s$ satisfies $w_s|_{\partial B_L}=0$ and $\Delta w_s=\Delta V_s$. 
        By the elliptic regularity theory, together with \eqref{polygrow} and \eqref{scale}, we have 
            \begin{align}\label{V-h}
                 \|V_s-h_s\|_L & \leq \|V_s-h_s\|_{H^2(B_L)} \nonumber\\
                  & \leq C_L \| \Delta V_s \|_L \nonumber\\
                  & \leq C_L s^2 k^2\|q_1\|_\infty\|V_s\|_L \nonumber\\
                  & \leq C_L s^2 L^{K+1}.
            \end{align}
        By scaling $B_L$ to the unit disk, the constant $C_L$ can be chosen as $CL^2$, where $C$ is independent of $L\geq1$.
        For each chosen $L$, take $s$ such that $C_L s^2\le1$. Then
            \begin{equation}\label{h}
                 \|h_s\|_L\le\|V_s\|_L+\|V_s-h_s\|_L\le(C+1)L^{K+1}.
            \end{equation}
        The constant $C+1$ in the last inequality is independent of $L$. 

        We next use the growth bound \eqref{h} to control the terms of high degree.
        We expand $h_s$ at the origin in the form
            \begin{equation*}
                h_s(y) = \sum_{m=0}^{\infty} H_{m,s}(y),
            \end{equation*}
        where $H_{m,s}$ is a homogeneous harmonic polynomial of degree $m$.
        Let $P_s=\sum_{m=0}^N H_{m,s}$ be its Taylor polynomial of order $N$ at the origin. 
        By the homogeneity of $H_{m,s}$ and the change of variables $y = (T/L)z$, we have
            \begin{align*}
                \left\|H_{m,s}\right\|_T^2
                =& \int_{B_L}\left|H_{m,s}\left(\frac{T}{L}z\right)\right|^2\left(\frac{T}{L}\right)^2\,\mathrm{d}z \\
                =& \left(\frac{T}{L}\right)^{2m+2}\left\|H_{m,s}\right\|_L^2.
            \end{align*}
        In polar coordinates, $H_{0,s}$ is constant and, for $m \geq 1$, we have
            \begin{equation*}
                H_{m,s}(r,\theta) = r^m\left(a_{m,s}\cos(m\theta) + b_{m,s}\sin(m\theta)\right).
            \end{equation*}
        Hence homogeneous harmonic polynomials of distinct degrees are orthogonal in $L^2(B_t)$ for every $t > 0$. 
        Applying this orthogonality to the tail $h_s-P_s$ on $B_T$ and using $T/L<1$, we obtain
            \begin{align}\label{h-P}
                \left\|h_s-P_s\right\|_T^2
                =& \sum_{m=N+1}^{\infty}\left\|H_{m,s}\right\|_T^2 \nonumber\\
                =& \sum_{m=N+1}^{\infty}\left(\frac{T}{L}\right)^{2(m+1)}\left\|H_{m,s}\right\|_L^2 \nonumber\\
                \leq& \left(\frac{T}{L}\right)^{2(N+2)}\sum_{m=N+1}^{\infty}\left\|H_{m,s}\right\|_L^2 \nonumber\\
                \leq& \left(\frac{T}{L}\right)^{2(N+2)}\left\|h_s\right\|_L^2.
            \end{align}
        Combining \eqref{h-P} with \eqref{V-h} and \eqref{h}, we have 
            \begin{equation*}
                 \|V_s-P_s\|_T\le C_Ls^2L^{K+1}+C T^{N+2}L^{K-N-1}.
            \end{equation*}

        Since $N=\lfloor K\rfloor$, the exponent $K-N-1$ is strictly negative. For the prescribed $T$ and $\eta$, choose $L>T$ sufficiently large so that the second term is at most $\eta/2$. With this $L$ fixed, choose $s_0>0$ so that $s_0L\leq r_0$, $C_Ls_0^2\leq1$ and $C_Ls_0^2 L^{K+1}\leq\eta/2$. Hence for $0<s<s_0$,
            \begin{equation*}
                \left\|V_s-P_s\right\|_T \leq \eta.
            \end{equation*}
        Moreover, since $B_1 \subseteq B_T$ and $\left\|V_s\right\|_1 = \sqrt{\pi}$, the reverse triangle inequality yields
            \begin{equation*}
                \left|\left\|P_s\right\|_1-\sqrt{\pi}\right|
                \leq \left\|P_s-V_s\right\|_1
                \leq \left\|P_s-V_s\right\|_T
                \leq \eta.
            \end{equation*}
        This proves \eqref{approx}.
    \end{proof}

\subsection{Laplace transforms of harmonic polynomials over sectors}\label{sub:sector}

    In this subsection, we establish a uniform lower bound for the Laplace transforms of harmonic polynomials over infinite sectors.
    Let $W$ be an infinite sector with vertex at the origin and opening angle $\omega\in[\omega_-,\omega_+]$. Let $d\in\mathbb{S}^1$ satisfy $d\cdot y\ge c_0|y|$ for all $y\in W$, with $c_0>0$. 
    We call a pair $(W,d)$ satisfying the above conditions an admissible pair.
    For a polynomial $P$, $1\le\lambda\le2$ and $\sigma=\pm1$, define
        \begin{equation*}
             F_{\lambda,\sigma}(y)=\exp[-\lambda(d+\sigma\mathrm{i} d^\perp)\cdot y],
             \qquad I_\sigma(\lambda)=\int_W P(y)F_{\lambda,\sigma}(y)\,\mathrm{d} y.
        \end{equation*}
    Since $|F_{\lambda,\sigma}(y)|\leq \mathrm{e}^{-c_0|y|}$ on $W$, these integrals converge absolutely.

    \begin{lemma}[A uniform lower bound for sector integrals]\label{lem:sector}
    Let $N\ge0$ be an integer and fix distinct nodes $\lambda_0,\ldots,\lambda_N\in[1,2]$. There exists $c_N>0$, depending only on $N$, the nodes, $\omega_-,\omega_+$ and $c_0$, such that for every $P\in\mathcal{H}_N$ and every admissible pair $(W,d)$,
        \begin{equation}\label{momentineq}
             \max_{\substack{0\le j\le N\\ \sigma=\pm1}}
             |I_\sigma(\lambda_j)|\ge c_N\|P\|_{L^2(B_1)}.
        \end{equation}
    \end{lemma}

    \begin{proof}
     If $N=0$, then $P=a_0$ and direct integration in polar coordinates gives $|I_\sigma(\lambda_0)|=\lambda_0^{-2}|a_0|\sin\omega$. This proves \eqref{momentineq} because $\|P\|_{L^2(B_1)}=\sqrt{\pi}|a_0|$ and $\sin\omega$ is uniformly positive. We may therefore assume $N\geq1$.
     
     We first separate the degrees by varying $\lambda$. Write $P=\sum_{m=0}^{N}H_m$, where $H_m$ is a homogeneous harmonic polynomial of degree $m$. Under the change of variables $z=\lambda y$, we have $\lambda W=W$.
        Therefore,
    \begin{equation*}
     \int_W H_m(y)F_{\lambda,\sigma}(y)\,\mathrm{d} y
     =\lambda^{-m-2}C_{m,\sigma},\qquad
     C_{m,\sigma}=\int_W H_m(z)F_{1,\sigma}(z)\,\mathrm{d} z.
    \end{equation*}
    Summing over $m$ and setting $t=1/\lambda$, we obtain a polynomial of degree at most $N$, namely
    \begin{equation}\label{momentpoly}
     \lambda^2 I_\sigma(\lambda)
     =C_{0,\sigma}+C_{1,\sigma}t+\cdots+C_{N,\sigma}t^N.
    \end{equation}
    Set $t_j = 1/\lambda_j$. Evaluating \eqref{momentpoly} at the prescribed nodes gives
    \begin{equation*}
    \begin{pmatrix}
    1 & t_0 & \cdots & t_0^N \\
    1 & t_1 & \cdots & t_1^N \\
    \vdots & \vdots & & \vdots \\
    1 & t_N & \cdots & t_N^N
    \end{pmatrix}
    \begin{pmatrix}
    C_{0,\sigma} \\
    C_{1,\sigma} \\
    \vdots \\
    C_{N,\sigma}
    \end{pmatrix}
    =
    \begin{pmatrix}
    \lambda_0^2 I_\sigma(\lambda_0) \\
    \lambda_1^2 I_\sigma(\lambda_1) \\
    \vdots \\
    \lambda_N^2 I_\sigma(\lambda_N)
    \end{pmatrix}.
    \end{equation*}
    Since the $t_j$ are distinct, the Vandermonde matrix on the left is invertible. Its inverse depends only on the fixed nodes, and $\lambda_j^2\le4$. Thus
    \begin{equation}\label{vandbound}
     \max_{0\le m\le N}|C_{m,\sigma}|
     \le C_N\max_{0\le j\le N}|I_\sigma(\lambda_j)|.
    \end{equation}

    We next use the two choices $\sigma = \pm 1$ to separate the two coefficients of each homogeneous harmonic polynomial of positive degree. Take the bisector of $W$ as the polar axis, with $-\omega/2 < \theta < \omega/2$, and let $\theta_d$ denote the signed angle from this axis to $d$. For $m \geq 1$, write
        \begin{equation*}
            H_m(r,\theta) = r^m\left(a_m\cos(m\theta) + b_m\sin(m\theta)\right), \qquad a_m, b_m \in \mathbb{C}.
        \end{equation*}
   Since $(d+\sigma\mathrm{i}d^\perp)\cdot y=r\mathrm{e}^{\sigma\mathrm{i}(\theta-\theta_d)}$ and $\cos(\theta-\theta_d)\geq c_0$, repeated integration by parts with respect to $r$ gives
        \begin{equation}\label{gamma}
            \int_0^\infty r^{m+1}\exp\left(-r\mathrm{e}^{\sigma\mathrm{i}(\theta-\theta_d)}\right)\,\mathrm{d}r
            = \Gamma(m+2)\mathrm{e}^{-\sigma\mathrm{i}(m+2)(\theta-\theta_d)}.
        \end{equation}
    For related estimates of truncated radial integrals, see \cite[Proposition 2.1]{DFL}. Set $\widetilde C_{m,\sigma} = \mathrm{e}^{-\sigma\mathrm{i}(m+2)\theta_d}C_{m,\sigma}/\Gamma(m+2)$. Then
        \begin{equation*}
            \widetilde C_{m,\sigma} = \int_{-\omega/2}^{\omega/2}
            \left(a_m\cos(m\theta) + b_m\sin(m\theta)\right)\mathrm{e}^{-\sigma\mathrm{i}(m+2)\theta}\,\mathrm{d}\theta.
        \end{equation*}
    Writing the exponential in terms of sine and cosine, we see that each mixed product is odd and integrates to zero. 
    Write $p=\sin\omega$ and $q_m=\sin((m+1)\omega)/(m+1)$. 
    By standard trigonometric identities, we obtain
        \begin{align*}
             \int_{-\omega/2}^{\omega/2}\cos(m\theta)\cos((m+2)\theta)\,\mathrm{d}\theta&=(p+q_m)/2,\\
             \int_{-\omega/2}^{\omega/2}\sin(m\theta)\sin((m+2)\theta)\,\mathrm{d}\theta&=(p-q_m)/2.
        \end{align*}
    Thus $2\widetilde C_{m,\sigma}=(p+q_m)a_m-\sigma\mathrm{i}(p-q_m)b_m$. 
    Adding and subtracting the equations for the two signs, respectively, gives
        \begin{equation}\label{angsplit}
             a_m=\frac{\widetilde C_{m,+}+\widetilde C_{m,-}}{p+q_m},
             \qquad b_m=\frac{\widetilde C_{m,-}-\widetilde C_{m,+}}{\mathrm{i}(p-q_m)}.
        \end{equation}
        
    The moduli of both denominators have a uniform positive lower bound. Indeed, since $0 < \omega < \pi$, we have 
        \begin{equation*}
            \left|\sin(2\omega)\right| = 2\sin\omega\left|\cos\omega\right| < 2\sin\omega.
        \end{equation*}
    By the sine addition formula,
        \begin{equation*}
            |\sin((j+1)\omega)| \leq |\sin(j\omega)| + \sin\omega, \qquad j \geq 1.
        \end{equation*}
    Iterating this inequality gives
        \begin{equation*}
            |\sin((m+1)\omega)| \leq |\sin(2\omega)| + (m-1)\sin\omega < (m+1)\sin\omega.
        \end{equation*}
    Thus $|q_m| < p$. Since $[\omega_-,\omega_+]\subset(0,\pi)$, we have $|p \pm q_m| \geq c > 0$ uniformly in $\omega$ and $m$.  
    For the constant term $H_0=a_0$, direct calculation gives $|C_{0,\sigma}|=|a_0|\sin\omega$.
   Combining this identity with \eqref{vandbound} and \eqref{angsplit}, and using $r\leq1$ on $B_1$, we conclude that
        \begin{equation*}
             \|P\|_{L^2(B_1)}\le\sqrt\pi\left(|a_0|+\sum_{m=1}^N(|a_m|+|b_m|)\right)
             \le C_N\max_{j,\sigma}|I_\sigma(\lambda_j)|.
        \end{equation*}
    This proves \eqref{momentineq}.
    \end{proof}

    \begin{remark}
The $N+1$ distinct decay parameters $\lambda_0,\ldots,\lambda_N$ separate the contributions of the homogeneous harmonic polynomials of different degrees. More precisely, for $\sigma=\pm1$, the coefficients $C_{0,\sigma},\ldots,C_{N,\sigma}$ can be determined from $I_\sigma(\lambda_0),\ldots,I_\sigma(\lambda_N)$.

Furthermore, for each $m=1,\ldots,N$, the two signs $\sigma=\pm1$ distinguish the angular coefficients $a_m$ and $b_m$ of $H_m$ from $C_{m,+}$ and $C_{m,-}$ through \eqref{angsplit}, while the constant coefficient $a_0$ can be determined directly from $C_{0,\sigma}$.

    \end{remark}

\subsection{Proof of the uniform lower bound}\label{sub:corner}

We return to the vertex $x_c$ and the direction $d$ from Section~\ref{sec:green}. We now transfer the estimate for polynomials on an infinite sector to the total field on $D_1$.

\begin{proposition}[A uniform lower bound for the corner integral]\label{prop:lower}
There exist $c_*>0$ and $0<s_*<r_0$, depending only on the a priori parameters, such that for every $0<s<s_*$,
\begin{equation}\label{lower}
\max_{1\le\lambda\le2,\ \sigma=\pm1}
 \left|\int_{D_1}\varphi_1(x)u_1(x)E_{s,\lambda,\sigma}(x)\,\mathrm{d} x\right|
 \ge c_*s^2 A_{x_c}(s).
\end{equation}
\end{proposition}

\begin{proof}

    Let $W_s=(D_1-x_c)/s$ and let $W$ be the infinite sector generated by the two sides of $D_1$ meeting at $x_c$, translated to the origin. Convexity gives $W_s\subset W$. 
    For any $y\in W$, we have $x_c+\tau y\in D_1\subset Q$
    for all sufficiently small $\tau>0$.
    Applying \eqref{eq:phase-decay}, we obtain
        \begin{equation*}
            \tau d\cdot y\geq c_0\tau|y|.
        \end{equation*}
    Dividing both sides by $\tau$ yields
        \begin{equation*}
            d\cdot y\geq c_0|y|,
            \qquad y\in W.
        \end{equation*}
    Hence $(W,d)$ is an admissible pair in the sense of Lemma~\ref{lem:sector}.
    
    We can therefore use the above sector estimate after rescaling the corner integral. The substitution $x=x_c+sy$ gives 
        \begin{align}\label{normalint}
             J_{\lambda,\sigma}
             &:=\frac{1}{s^2 A(s)}\int_{D_1}\varphi_1u_1 E_{s,\lambda,\sigma}\,\mathrm{d} x
             =\int_{W_s}\varphi_1(x_c+sy)V_s(y)G_{s,\lambda,\sigma}(y)\,\mathrm{d} y,\\
             G_{s,\lambda,\sigma}(y)
             &=\exp\big[-\lambda d\cdot y-\sigma\mathrm{i}\sqrt{\lambda^2+k^2s^2}\,d^\perp\cdot y\big].\notag
        \end{align}
    Fix $N = \lfloor K \rfloor$ and take $\lambda_j = 1 + j/N$ for $j = 0, \ldots, N$, where $K \geq 1$. Thus the constant $c_N$ in Lemma~\ref{lem:sector} depends only on the a priori parameters. 
    Let $T \geq 1$ and $0 < \eta < \sqrt{\pi}/2$ be fixed. 
    If $0 < s < s_0(T, \eta)$ and $sT<\ell$, then we have $W_s \cap B_T = W \cap B_T =: U_T$.
    Let $P_s$ be the harmonic polynomial given by Lemma \ref{lem:approx} and set
        \begin{equation*}
            a = \varphi_1(x_c), \qquad \varphi_s(y) = \varphi_1(x_c + sy).
        \end{equation*}
    For simplicity, let $G = G_{s,\lambda,\sigma}$ and $F = F_{\lambda,\sigma}$. We decompose the integral in \eqref{normalint} as follows:
        \begin{align} \label{decomposition}
            J_{\lambda,\sigma}
            =& a\int_W P_s F\,\mathrm{d}y 
            + \int_{U_T}(\varphi_s-a)V_s G\,\mathrm{d}y
            + a\int_{U_T}(V_s-P_s)G\,\mathrm{d}y \notag \\
            &+ a\int_{U_T}P_s(G-F)\,\mathrm{d}y 
            + \int_{W_s\setminus B_T}\varphi_s V_s G\,\mathrm{d}y
            - a\int_{W\setminus B_T}P_s F\,\mathrm{d}y.
        \end{align}
    Denote the leading term on the right-hand side of \eqref{decomposition} by
    \begin{equation*}
     M_{\lambda,\sigma} := a\int_W P_s(y)F_{\lambda,\sigma}(y)\,\mathrm{d}y.
    \end{equation*}
    By \eqref{approx}, \eqref{momentineq} and $|a| \geq \mu$, there exists a pair $(\lambda_*,\sigma_*) \in \{\lambda_0,\ldots,\lambda_N\}\times\{-1,1\}$ such that
    \begin{equation}\label{mainmoment}
     |M_{\lambda_*,\sigma_*}|
     \geq |a|c_N\|P_s\|_1
     \geq \frac{\mu c_N\sqrt{\pi}}{2}.
    \end{equation}
    
    We next estimate the remainder terms in \eqref{decomposition}, uniformly in $\lambda$ and $\sigma$. We first consider the three integrals over $U_T$.
    By the H\"older continuity of $\varphi_1$, we have $|\varphi_s-a| \leq \mathcal{M}(sT)^\alpha$. Since $|G| \leq 1$ and $|U_T|^{1/2} \leq \sqrt{\pi}T$, it follows from \eqref{polygrow} that
        \begin{equation*}
            \int_{U_T}\left|(\varphi_s-a)V_s G\right|\,\mathrm{d}y
            \leq \mathcal{M}(sT)^\alpha\sqrt{\pi}T\left\|V_s\right\|_T
            \leq C_T s^\alpha.
        \end{equation*}
    Similarly, by \eqref{approx} and $|a| \leq \mathcal{M}$, we obtain
        \begin{equation*}
            \int_{U_T}\left|a(V_s-P_s)G\right|\,\mathrm{d}y
            \leq \mathcal{M}\sqrt{\pi}T\left\|V_s-P_s\right\|_T
            \leq C_T\eta.
        \end{equation*}
    It remains to estimate the third term. Note that $F$ and $G$ have the same exponential decay factor $\mathrm{e}^{-\lambda d\cdot y}$. For any $v, w \in \mathbb{R}$, we have
        \begin{equation*}
            \left|\mathrm{e}^{\mathrm{i}v}-\mathrm{e}^{\mathrm{i}w}\right|
            = 2\left|\sin\left(\frac{v-w}{2}\right)\right|
            \leq |v-w|.
        \end{equation*}
    Using this inequality together with $\lambda \geq 1$ and $d\cdot y \geq c_0|y|$, we deduce that
        \begin{align*}
            |G-F|
            =& \mathrm{e}^{-\lambda d\cdot y}
            \left|\mathrm{e}^{-\sigma\mathrm{i}\sqrt{\lambda^2+k^2s^2}\,d^\perp\cdot y}
            -\mathrm{e}^{-\sigma\mathrm{i}\lambda d^\perp\cdot y}\right| \\
            \leq& \mathrm{e}^{-\lambda d\cdot y}
            \left(\sqrt{\lambda^2+k^2s^2}-\lambda\right)|d^\perp\cdot y| \\
            \leq& \mathrm{e}^{-c_0|y|}
            \frac{k^2s^2}{\sqrt{\lambda^2+k^2s^2}+\lambda}|y| \\
            \leq& \frac{k^2}{2}s^2|y|\mathrm{e}^{-c_0|y|}.
        \end{align*}
    Moreover, by \eqref{approx} and \eqref{polygrow}, we have
        \begin{equation*}
            \left\|P_s\right\|_T \leq \left\|V_s\right\|_T + \eta \leq CT^{K+1} + \eta.
        \end{equation*}
    Hence, by the Cauchy--Schwarz inequality,
        \begin{equation*}
            \int_{U_T}\left|aP_s(G-F)\right|\,\mathrm{d}y
            \leq \frac{\mathcal{M}k^2}{2}s^2\left\|P_s\right\|_T
            \left\||y|\mathrm{e}^{-c_0|y|}\right\|_{L^2(B_T)}
            \leq C_Ts^2.
        \end{equation*}
    Combining the above three estimates yields
        \begin{equation}\label{inner-error}
            \left|\int_{U_T}\left(\varphi_s V_s G - aP_s F\right)\,\mathrm{d}y\right|
            \leq C_T\left(s^\alpha + \eta + s^2\right),
        \end{equation}
    where $C_T$ depends only on $T$ and the a priori parameters.

    It remains to estimate the two integrals outside $B_T$.    
    We first show that
        \begin{equation*}
            |V_s(y)| \leq C|y|^K, \qquad y \in W_s, \quad |y| \geq 1.
        \end{equation*}
    Set $r = |y|$. If $2sr \leq r_0$, let $v(z) = u_1(x_c + srz)$. Then
        \begin{equation*}
             \Delta_z v(z) = -s^2r^2k^2q_1(x_c + srz)v(z).
        \end{equation*}
    By the interior elliptic estimate and the Sobolev embedding $H^2(B_1) \hookrightarrow L^\infty(B_1)$, we have
        \begin{equation*}
             \|v\|_{L^\infty(B_1)}
             \leq C\|v\|_{H^2(B_1)}
             \leq C\|v\|_{L^2(B_2)}.
        \end{equation*}
    By the change of variables $x = x_c + srz$, we have
        \begin{align*}
             \|v\|_{L^2(B_2)}^2
             =& \int_{B_2}|u_1(x_c + srz)|^2\,\mathrm{d}z\\
             =& \frac{1}{s^2r^2}\int_{B_{2sr}(x_c)}|u_1(x)|^2\,\mathrm{d}x
             = \frac{1}{s^2r^2}\|u_1\|_{L^2(B_{2sr}(x_c))}^2.
        \end{align*}
    Since $\|v\|_{L^\infty(B_1)} = \|u_1\|_{L^\infty(B_{sr}(x_c))}$, it follows that
        \begin{equation*}
             \|u_1\|_{L^\infty(B_{sr}(x_c))}
             \leq \frac{C}{sr}\|u_1\|_{L^2(B_{2sr}(x_c))}.
        \end{equation*}
    Consequently, by the definition of $A(s)$ and the growth estimate in \eqref{mass}, we obtain
        \begin{align*}
             |V_s(y)|
             \leq& \frac{\|u_1\|_{L^\infty(B_{sr}(x_c))}}{A(s)}\\
             \leq& \frac{C}{srA(s)}\|u_1\|_{L^2(B_{2sr}(x_c))}
             \leq C\frac{A(2sr)}{A(s)}
             \leq Cr^K.
        \end{align*}
    If $2sr > r_0$, the a priori bound on the scattered field and the Sobolev embedding give
        \begin{equation*}
             \|u_1\|_{L^\infty(D_1)}
             \leq 1 + C\|u_1^s\|_{H^2(B_{2R})}
             \leq 1 + CS.
        \end{equation*}
    Hence, by the lower bound in \eqref{mass},
        \begin{equation*}
             |V_s(y)| \leq Cs^{-K}
             \leq C\left(\frac{2r}{r_0}\right)^K
             \leq Cr^K.
        \end{equation*}

    We next derive a similar bound for $P_s$. In polar coordinates, write
        \begin{equation*}
             P_s(r,\theta) = a_{0,s} + \sum_{m=1}^N r^m
             \left(a_{m,s}\cos(m\theta) + b_{m,s}\sin(m\theta)\right).
        \end{equation*}
    By the orthogonality of the trigonometric functions and \eqref{approx},
        \begin{equation*}
             \|P_s\|_1^2
             = \pi |a_{0,s}|^2 + \pi\sum_{m=1}^N
             \frac{|a_{m,s}|^2 + |b_{m,s}|^2}{2m+2}
             \leq 4\pi.
        \end{equation*}

    Thus all the coefficients are uniformly bounded. Since $r = |y| \geq 1$ and $N \leq K$, we obtain
        \begin{align*}
             |P_s(y)|
             \leq& |a_{0,s}| + \sum_{m=1}^N r^m\left(|a_{m,s}| + |b_{m,s}|\right)\\
             \leq& C\sum_{m=0}^N r^m \\
             \leq& C(N+1)r^N \\
             \leq& C|y|^K.
        \end{align*}
    By \eqref{eq:phase-decay}, $|G| \leq \mathrm{e}^{-c_0|y|}$ on $W_s$ and $|F| \leq \mathrm{e}^{-c_0|y|}$ on $W$. Using the above estimates and integrating in polar coordinates, we obtain
        \begin{align*}
             &\int_{W_s\setminus B_T}|\varphi_s V_s G|\,\mathrm{d}y
             + \int_{W\setminus B_T}|aP_s F|\,\mathrm{d}y\\
             \leq& C\int_{\mathbb{R}^2\setminus B_T}
             |y|^K\mathrm{e}^{-c_0|y|}\,\mathrm{d}y\\
             \leq& C\int_T^\infty r^{K+1}\mathrm{e}^{-c_0r}\,\mathrm{d}r\\
             \leq& C\mathrm{e}^{-c_0T/2}
             \int_0^\infty r^{K+1}\mathrm{e}^{-c_0r/2}\,\mathrm{d}r\\
             =& C\mathrm{e}^{-c_0T/2}
             \left(\frac{2}{c_0}\right)^{K+2}\Gamma(K+2)
             \leq C\mathrm{e}^{-c_0T/2}.
        \end{align*}
    Together with \eqref{inner-error}, this yields
        \begin{equation}\label{fullerror}
             \left|J_{\lambda,\sigma}
             - a\int_W P_s(y)F_{\lambda,\sigma}(y)\,\mathrm{d}y\right|
             \leq C\mathrm{e}^{-c_0T/2}
             + C_T\left(\eta + s^\alpha + s^2\right),
        \end{equation}
    uniformly for $\lambda \in [1,2]$ and $\sigma = \pm 1$. Here $C$ is independent of $T$, $\eta$ and $s$, while $C_T$ is independent of $\eta$ and $s$.

    We can now choose the parameters in order.
    Set $b = \mu c_N\sqrt{\pi}/4$. We first choose $T \geq 1$ sufficiently large such that
        \begin{equation*}
             C\mathrm{e}^{-c_0T/2} \leq \frac{b}{3}.
        \end{equation*}
    With $T$ fixed, choose $0 < \eta < \sqrt{\pi}/2$ sufficiently small such that
        \begin{equation*}
             C_T\eta \leq \frac{b}{3}.
        \end{equation*}
    Then we choose $L > T$ as in the proof of Lemma \ref{lem:approx}. Finally, choose $0 < s_* < s_0(T,\eta)$ sufficiently small such that, for all $0 < s < s_*$,
        \begin{equation*}
             sL \leq r_0, \qquad sT < \ell, \qquad
             C_T\left(s^\alpha + s^2\right) \leq \frac{b}{3}.
        \end{equation*}
    All these choices depend only on the a priori parameters.

    For each $0 < s < s_*$, let $(\lambda_*,\sigma_*)$ be the pair given by \eqref{mainmoment}. By \eqref{fullerror} and the above choices of parameters, we have
        \begin{equation*}
             \left|J_{\lambda_*,\sigma_*} - M_{\lambda_*,\sigma_*}\right|
             \leq C\mathrm{e}^{-c_0T/2} + C_T\left(\eta + s^\alpha + s^2\right)
             \leq b.
        \end{equation*}
    Combining this with \eqref{mainmoment}, we obtain
        \begin{equation*}
             |J_{\lambda_*,\sigma_*}|
             \geq |M_{\lambda_*,\sigma_*}|
             - \left|J_{\lambda_*,\sigma_*} - M_{\lambda_*,\sigma_*}\right|
             \geq 2b - b = b.
        \end{equation*}
    Recalling \eqref{normalint}, we obtain
        \begin{align*}
             &\max_{\substack{1 \leq \lambda \leq 2\\ \sigma = \pm 1}}
             \left|\int_{D_1}\varphi_1(x)u_1(x)E_{s,\lambda,\sigma}(x)\,\mathrm{d}x\right|\\
             \geq& \left|\int_{D_1}\varphi_1(x)u_1(x)E_{s,\lambda_*,\sigma_*}(x)\,\mathrm{d}x\right|\\
             =& s^2 A_{x_c}(s)|J_{\lambda_*,\sigma_*}|\\
             \geq& b s^2 A_{x_c}(s).
        \end{align*}
    This proves \eqref{lower} with $c_* = b$.
\end{proof}

\section{Proof of the main theorem}\label{sec:proof}

\begin{proof}[Proof of Theorem \ref{shape stability}]
Recall that
\begin{equation*}
 H = d_H\left(\overline{D_1},\overline{D_2}\right), \qquad
 \varepsilon = \left\|u_1^\infty - u_2^\infty\right\|_{L^2(\mathbb{S}^1)}.
\end{equation*}
If $H = 0$, the conclusion is immediate. Assume $H>0$ and choose $x_c$ as in Section~\ref{sec:green}. We first work with $0<\varepsilon\leq\varepsilon_m$, where $\varepsilon_m$ is given by Lemma~\ref{lem:far-field}.

By Lemma \ref{lem:mass} and Proposition \ref{prop:lower}, for every $0 < s < s_*$, we have
\begin{equation*}
 \max_{\substack{1 \leq \lambda \leq 2\\ \sigma = \pm 1}}
 \left|\int_{D_1}\varphi_1 u_1 E_{s,\lambda,\sigma}\,\mathrm{d}x\right|
 \geq c_*s^2 A_{x_c}(s)
 \geq cs^{K+2}.
\end{equation*}
On the other hand, by \eqref{upper},
\begin{equation*}
 \max_{\substack{1 \leq \lambda \leq 2\\ \sigma = \pm 1}}
 \left|\int_{D_1}\varphi_1 u_1 E_{s,\lambda,\sigma}\,\mathrm{d}x\right|
 \leq C\left(s^{-1}\delta + \mathrm{e}^{-c_0H/s}\right),
\end{equation*}
where $\delta$ is defined as in Proposition \ref{prop:upper}. Combining the above two estimates, we have 
\begin{equation}\label{match}
 cs^{K+2} \leq Cs^{-1}\delta + C\mathrm{e}^{-c_0H/s},
 \qquad 0 < s < s_*.
\end{equation}

To absorb the exponential term in \eqref{match}, we choose $0 < t_0 < 1$ sufficiently small such that $t_0^2 < s_*$ and set
\begin{equation*}
 t = \min\{H,t_0\}, \qquad s = t^2.
\end{equation*}
Since $H \geq t$, we have
\begin{equation*}
 \frac{H}{s} = \frac{H}{t^2} \geq \frac{1}{t},
 \qquad \mathrm{e}^{-c_0H/s} \leq \mathrm{e}^{-c_0/t}.
\end{equation*}
Substituting this into \eqref{match}, we obtain
\begin{equation*}
 ct^{2(K+2)} \leq Ct^{-2}\delta + C\mathrm{e}^{-c_0/t}.
\end{equation*}
We may take $t_0$ sufficiently small so that
\begin{equation*}
 C\mathrm{e}^{-c_0/t} \leq \frac{c}{2}t^{2(K+2)},
 \qquad 0 < t \leq t_0.
\end{equation*}
Absorbing the exponential term into the left-hand side gives
\begin{equation*}
 \frac{c}{2}t^{2(K+2)} \leq Ct^{-2}\delta.
\end{equation*}
Multiplying both sides by $t^2$, we obtain
\begin{equation}\label{last}
 t^{2(K+3)} \leq C\delta.
\end{equation}

It remains to show that the minimum defining $t$ is attained at $H$.
Since $\delta$ tends to zero as $\varepsilon$ decreases to zero,
we may choose $0 < \varepsilon_0 \leq \varepsilon_m$ sufficiently small such that
\begin{equation*}
t^{2(K+3)} \leq C\delta < t_0^{2(K+3)}, \qquad 0 < \varepsilon < \varepsilon_0.
\end{equation*}
It follows from \eqref{last} that $t < t_0$, which implies $t = H$. Consequently,
\begin{equation*}
 H^{2(K+3)} \leq C\delta,
 \qquad H \leq C\delta^{\frac{1}{2(K+3)}}.
\end{equation*}
Substituting the expression for $\delta$ into the above estimate yields
\begin{equation}\label{result}
 d_H\left(\overline{D_1},\overline{D_2}\right)
 \leq C\left[\log\log\left(\frac{S}{\varepsilon}\right)\right]^{-\frac{1}{4(K+3)}},
 \qquad 0 < \varepsilon < \varepsilon_0.
\end{equation}
This proves \eqref{shape-stability}.

\end{proof}

\section*{Acknowledgements}

The research of RS was supported in part by National Key R$\&$D Program of China (No.2023YFA1009002);
The research of GY was supported in part by National Natural Science Foundation of China (No.11771074 and No.12371421)

\end{document}